\documentclass[runningheads]{llncs}

\usepackage[T1]{fontenc}
\usepackage{newtxtext}
\usepackage[varvw]{newtxmath}
\usepackage{graphicx}
\usepackage{amsmath}
\usepackage{booktabs}
\usepackage{mathtools}
\usepackage{url}
\usepackage{xcolor}
\usepackage{tikz}
\usepackage{pgfplots}
\usepackage{siunitx}
\usepackage[breaklinks=true,colorlinks=true,citecolor=blue!50!black,linkcolor=blue!60!black,urlcolor=blue!60!black]{hyperref}
\pgfplotsset{compat=1.18}
\usepgfplotslibrary{groupplots}

\providecommand{\Description}[1]{}

\DeclareMathOperator{\GM}{GM}
\DeclareMathOperator{\GSD}{GSD}
\newcommand{\define}{\coloneqq}

\spnewtheorem*{loopdefinition}{Definition}{\bfseries}{\itshape}
\newcommand{\LPTableRows}{%
\multicolumn{5}{@{}l}{\textit{Simplex}} \\
HiGHS & 114 / 42 & \textbf{1.596} / \textbf{1.697} & 2.872 / 3.311 & -- \\
Clp & 112 / 42 & \textbf{1.435} / \textbf{1.484} & 2.971 / 2.912 & -- \\
SoPlex & 113 / 42 & \textbf{1.516} / \textbf{1.420} & 2.917 / 2.677 & -- \\
Xpress simplex & 114 / 42 & -- & 2.740 / 2.641 & \textbf{1.805} / \textbf{1.614} \\
\addlinespace
\multicolumn{5}{@{}l}{\textit{Interior-point}} \\
HiGHS HiPo & 112 / 42 & \textbf{1.498} / \textbf{1.537} & 3.097 / 2.434 & -- \\
Clarabel & 74 / 42 & \textbf{1.487} / \textbf{1.424} & 2.692 / 2.768 & -- \\
Clp barrier & 70 / 42 & \textbf{1.439} / \textbf{1.462} & 4.845 / 3.838 & -- \\
Xpress barrier & 113 / 42 & -- & 3.138 / \textbf{2.270} & \textbf{2.203} / 2.740 \\%
}
\newcommand{\LPInstanceN}{%
114%
}
\newcommand{\LPCommonInstanceN}{%
42%
}
\newcommand{\LPWithinLoopGSDMin}{%
1.435%
}
\newcommand{\LPWithinLoopGSDMax}{%
1.596%
}
\newcommand{\LPWithinCommonLoopGSDMin}{%
1.420%
}
\newcommand{\LPWithinCommonLoopGSDMax}{%
1.697%
}
\newcommand{\LPXpressSimplexNativeGSD}{%
1.805%
}
\newcommand{\LPXpressBarrierNativeGSD}{%
2.203%
}
\newcommand{\LPCrossInstanceRange}{%
43--113%
}
\newcommand{\LPCrossLoopGSDMin}{%
1.513%
}
\newcommand{\LPCrossLoopGSDMax}{%
1.858%
}
\newcommand{\LPCrossSimplexIterationGSDRange}{%
2.182--2.906%
}
\newcommand{\LPCrossBarrierIterationGSDRange}{%
2.611--3.151%
}
\newcommand{\LPCrossSlowdownRange}{%
1.005--1.130%
}
\newcommand{\LPCrossCorrectPctMin}{%
81.2%
}
\newcommand{\LPCrossCorrectPctMax}{%
97.3%
}
\newcommand{\LPCrossMixedSlowdownRange}{%
1.022--1.068%
}

\newcommand{\MIPPairedTableRows}{%
SCIP & 256 / 54 & \textbf{1.497} / \textbf{1.510} & 4.240 / 4.714 & 29.136 / 34.055 & 4.347 / 5.616 \\
HiGHS & 227 / 54 & \textbf{1.502} / \textbf{1.542} & 4.108 / 5.279 & 33.746 / 57.002 & -- \\
CBC & 124 / 54 & \textbf{1.267} / \textbf{1.249} & 9.825 / 12.690 & 26.819 / 34.094 & -- \\
CP-SAT & 126 / 54 & \textbf{1.447} / \textbf{1.407} & -- & 3.298 / 2.935 & 2.276 / 2.638 \\
Xpress & 239 / 54 & -- & 3.594 / 3.090 & 22.945 / 35.178 & \textbf{1.415} / \textbf{1.438} \\
}

\newcommand{\ConcN}{223}
\newcommand{\ConcNineSpeedup}{1.238}
\newcommand{\ConcNineReduction}{19.2}
\newcommand{\ConcNineWins}{146}
\newcommand{\ConcNineWinPct}{65.5}
\newcommand{\ConcNineNodeReduction}{43.5}
\newcommand{\ConcNineIterationReduction}{25.5}
\newcommand{\ConcNineIterationN}{219}
\newcommand{\TerminalNativeWait}{3.38}
\newcommand{\TerminalNativeWaitRatio}{1.00}

\newcommand{\ConcNativeSyncs}{9.4}
\newcommand{\TerminalLoopWait}{0.92}
\newcommand{\TerminalLoopWaitRatio}{0.27}
\newcommand{\TerminalLoopWaitReduction}{72.7}
\newcommand{\ConcLoopSyncs}{17.4}
\newcommand{\TerminalDoubleWait}{1.12}
\newcommand{\TerminalDoubleWaitRatio}{0.33}
\newcommand{\TerminalDoubleWaitReduction}{66.8}
\newcommand{\ConcAdjustedDoubleSyncs}{9.9}
\newcommand{\TerminalCampaignN}{270}
\newcommand{\TerminalExcludedN}{6}
\newcommand{\ConcFullN}{264}
\newcommand{\ConcPAROneReduction}{16.6}
\newcommand{\ConcDoublePAROneReduction}{18.1}
\newcommand{\ConcNativePAROneGM}{280.1}
\newcommand{\ConcNativeSolved}{237}
\newcommand{\ConcNativeTimeouts}{26}
\newcommand{\ConcLoopPAROneGM}{233.7}
\newcommand{\ConcLoopSolved}{228}
\newcommand{\ConcLoopTimeouts}{35}
\newcommand{\ConcDoublePAROneGM}{229.4}
\newcommand{\ConcDoubleSolved}{232}

\newcommand{\ConcPAROneRatio}{0.83}
\newcommand{\ConcDoublePAROneRatio}{0.82}

\begin{document}
\raggedbottom

\title{An Automatic Deterministic Work Measure for Optimization Solvers}

\author{Mohammed Ghannam\inst{1} \and
        Dominik Kamp\inst{1} \and
        Gioni Mexi\inst{1} \and
        Marc E. Pfetsch\inst{2} \and
        Sebastian Pokutta\inst{1,3}}

\authorrunning{M. Ghannam et al.}

\institute{Zuse Institute Berlin, Berlin, Germany\\
  \email{ghannam@zib.de} (corresponding author)
  \and
  Technische Universit\"at Darmstadt, Darmstadt, Germany
  \and
  Technische Universit\"at Berlin, Berlin, Germany}

\maketitle

\begin{abstract}
Computational benchmarks of optimization solvers typically use solving time
to compare performance. However, solving time depends on the computational work
performed by the solver as well as hardware, system load, and the compiler used.
Counts such as simplex iterations or
branch-and-bound nodes provide additional insight, but capture only part
of a solver's work.
We therefore propose counting loop iterations across solver components,
using these \emph{loop counts} as a deterministic, hardware-independent
measure of computational work.
To obtain these counts, we developed
\texttt{rucks}, a tool that parses
source code into syntax trees to identify loops, automatically inserts
counters, and efficiently aggregates their counts during execution.
We evaluate its behavior on linear and mixed-integer programming solvers, where loop counts
track running-time differences more closely than simplex iteration and node
counts, both across instances and between solvers. Within individual solvers,
their tracking accuracy exceeds that of SCIP's and CP-SAT's native work
measures and, in MIP experiments, is comparable to that of Xpress's native
work units. The instrumentation adds less than \SI{5}{\percent} overhead on average.
Within a solver, loop counts can also serve as a deterministic clock for
imposing work limits or coordinating parallel search. We demonstrate the
latter by using accumulated loop counts to determine when concurrent SCIP workers exchange
information. Compared with SCIP's native work-based clock, this reduces solve
time by \SI{\ConcPAROneReduction}{\percent} and, on instances solved by all settings,
waiting time per synchronization by \SI{\TerminalLoopWaitReduction}{\percent}.

\emergencystretch=1em
\end{abstract}

\section{Introduction}
\label{short:intro}

Optimization solvers combine many interacting algorithms whose effects on
performance are difficult to predict in isolation. A change that improves
performance on one problem instance may be detrimental on another, and its
benefits can depend on parameter settings and computing environments.
Computational benchmarking is therefore central to solver development,
both to evaluate changes and to understand their effects. This requires
accounting for both the computational work performed by a solver and the
conditions under which that work executes.

Solving time captures their combined effect. It depends on algorithmic
decisions, but also on hardware, system load, compiler optimizations, and
memory layout. Other programs running on the same machine can slow a solver
down~\cite{beyerReliableBenchmarkingRequirements2019}, and processors
can change their speed during a run in response to system load and
temperature~\cite{miftakhutdinovPredictingPerformanceImpact2012}.
Compiler optimizations and the organization of data also influence execution
time. Thus, an implementation that performs more operations may nevertheless
run faster. Even seemingly incidental choices can affect performance.
Mytkowicz et al.~\cite{mytkowiczProducingWrongData2009} show that changes to the environment variables and linking order can change where the program is loaded into memory
and can lead to contradictory conclusions about the benefits of
compiler optimization levels. These influences obscure the algorithmic
differences that a computational study aims to understand.

Work measures provide a complementary view of the computation behind
measured solving times~\cite{ahujaUseRepresentativeOperation1996}.
Familiar examples include simplex iteration counts
in linear programming (LP)~\cite{dantzigLinearProgramming1963} and
branch-and-bound node counts in mixed-integer programming
(MIP)~\cite{landAutomaticMethod1960}.
To help explain performance, a work measure should cover enough of the
computation and track differences in computational effort accurately.
Node counts illustrate how a work measure can fall short in both respects. They omit work performed before
search begins, and individual nodes can take substantially different amounts
of time to process.
To account for differences in the work required to process individual nodes,
solvers such as SCIP~\cite{hojnySCIPOptimizationSuite2025}
and CP-SAT~\cite{perronCPSATLP2023} combine counts of finer-grained operations
into weighted work measures~\cite{scip-deterministic-time,cp-sat-deterministic-time}.
Constructing such a measure requires choosing which operations represent the
solver's work and assigning weights to reflect their relative costs.
Commercial solvers such as Gurobi, Xpress, and CPLEX also provide
proprietary work measures~\cite{gurobi,xpress,cplex}.

Beyond benchmarking, work measures can also guide solver execution.
Optimization solvers use work measures to impose reproducible limits or
determine when concurrent workers exchange
information~\cite{achterbergDeterministicParallelizationAtomic2013,bertholdParallelizationFICOXpressOptimizer2018}.
These uses motivate \emph{deterministic} work measures, which yield the same
value whenever the same sequence of operations is executed. However, this
does not require the solver itself to be deterministic, since different
execution paths may produce different work values.

In this paper, we propose counting loop iterations as a deterministic work
measure. Loops explicitly represent repeated execution of algorithmic steps,
making loop iterations a natural candidate for measuring computational work.
A patent by Achterberg et
al.~\cite{achterbergDeterministicParallelizationAtomic2013} describes deterministic
time based on counts of memory accesses, with a counting procedure that weights
loop iterations by their memory accesses per iteration.
We instead count each loop iteration equally. This gives a common counting
rule across solvers and allows automatic collection without analysing the
operations within each loop body or choosing weights to reflect their
execution costs.

We implement this counting rule in \texttt{rucks}\footnote{\url{https://github.com/ZIB-IOL/rucks}},
a tool we developed to automatically instrument source code and collect loop counts.
Counting loop iterations throughout an implementation captures repeated work
across its components without selecting a separate measure for each one.
We evaluate how well loop counts measure computational work in MIP solvers
and in LP solvers based on simplex and interior-point
methods~\cite{wrightPrimalDual1997}. Additionally, we examine their use as a
logical clock for concurrent MIP search. The evaluation addresses three
research questions:
\begin{enumerate}
\item For a given solver, how well do loop counts track running-time
differences across instances and, for a fixed instance, across random seeds,
and how much overhead does collecting them induce?
\item How well do loop counts track 
running-time differences between
solvers on the same instances?
\item\label{rq:concurrent} How effective are loop counts as a logical clock for coordinating
concurrent search?
\end{enumerate}

Within a solver, loop counts track running-time differences across instances
and across random seeds more closely than node and LP iteration counts.
They also track time more closely than the native deterministic-time measures
in SCIP and CP-SAT. Collecting loop counts adds average overhead below \SI{3.3}{\percent} in eight
of the ten tested configurations and below \SI{5}{\percent} in all ten.
Between solvers on the same instances, loop counts track running-time
differences more closely than node and LP iteration counts, even when the
solvers use different algorithm families, such as simplex and interior-point
methods. In the MIP experiments, they achieve tracking accuracy comparable to
Xpress's native work measure, using an automatically collected count without
selecting solver-specific operations or tuning weights.
We also demonstrate the use of loop counts as a deterministic clock for
coordinating information exchange between concurrent SCIP workers. Compared
with SCIP's native clock, this reduces solve time by \SI{\ConcPAROneReduction}{\percent} and,
on instances solved by all settings, waiting time per synchronization by
\SI{\TerminalLoopWaitReduction}{\percent}.

The paper is organized as follows. We first define the loop count measure and
describe its automatic collection with \texttt{rucks} (Section~\ref{short:method}).
We then evaluate how closely loop counts track running-time differences across
instances, across random seeds within SCIP, and between solvers, and measure
the overhead of collecting them
(Section~\ref{short:experiments}). Finally, we apply loop counts as a logical
clock for coordinating concurrent SCIP workers and evaluate its effect on
solving time and synchronization overhead (Section~\ref{sec:concurrent-sync}).

\section{Loop counts as a deterministic work measure}
\label{short:method}
We measure computational work through repeated execution of source-code loops.
For a set of source files, the \emph{loop count} is the total number of
entries into loop bodies during execution. Each entry contributes one unit,
regardless of the operations performed within the corresponding body.
Loop iterations capture repeated work across different components of a solver
using a common counting rule. Other measures can depend on how repeated work
is divided into routines. For example, function-call counts change when part
of a loop body is extracted into a helper function, even though the loop
count remains unchanged.
Counts
of selected arithmetic operations, such as additions or multiplications,
capture only particular kinds of computation, whereas loops also express
repeated comparisons and data-structure traversals.
Loop counts also capture how repeated work grows with input size. A scan over
$n$ elements contributes $n$ iterations, while two nested loops that each
traverse all $n$ elements contribute $n+n^2 = \Theta(n^2)$ iterations. Counts collected for
individual routines can therefore help identify linear or quadratic growth in
their iterative work.

We count each loop iteration equally rather than assigning weights to
individual loops because weights fitted to execution time would reflect the
compiler, hardware, and workloads used for calibration. By avoiding this
calibration, equal weighting provides a common counting rule across
solvers. However, loop bodies can differ substantially in cost, so equal loop
counts need not represent equal computational effort. How closely loop counts
track running-time differences is therefore an empirical question that we
evaluate in Section~\ref{short:experiments}.

We collect loop counts directly from selected source files so that the counting
rule is independent of the compiler and target architecture, while allowing
each solver to retain its existing compiler toolchain. This also lets us control which
parts of the implementation contribute to the count. By comparison,
machine-instruction counts depend on the compiled program and can change with
compiler settings or target architecture even when the source code is unchanged.
Counting at the level of LLVM intermediate
representation\footnote{\url{https://llvm.org/docs/LangRef.html}} is largely machine-independent but restricts the
available toolchains and makes the rule depend on compiler frontend translation and
potentially compiler optimizations. The source-level rule is therefore portable
across platforms, although the resulting counts may differ when
platform-dependent behavior, such as floating-point rounding, changes the
execution path.

Coverage is nevertheless incomplete. Work in uninstrumented
libraries does not contribute to the count, and straight-line code and
recursive calls make no direct contribution unless they execute instrumented
loops. The count is also sensitive to source-level transformations.
Loop fusion (combining loops into a single loop) and manual unrolling
(explicitly repeating the loop body to perform several iterations in one) can
reduce both the loop count and execution time, although not necessarily in
the same proportion. The count therefore remains a property of the
implementation rather than an invariant of the underlying algorithm.

\begin{figure}[tbp]
\centering
\definecolor{rucksaccent}{HTML}{287D80}
\definecolor{rucksinsert}{HTML}{C46516}
\resizebox{\textwidth}{!}{%
\begin{tikzpicture}[
  font=\footnotesize,
  panel/.style={draw=black!35, rounded corners=2pt, fill=black!3,
    align=left, inner sep=4.5pt, font=\ttfamily\footnotesize},
  ast/.style={draw=black!45, rounded corners=2pt, fill=white,
    font=\ttfamily\scriptsize, inner sep=2.2pt, minimum height=4.2mm},
  astmark/.style={ast, draw=rucksinsert, line width=0.9pt,
    fill=rucksinsert!8, text=rucksinsert, font=\ttfamily\scriptsize},
  head/.style={font=\footnotesize, text=black!70},
  note/.style={font=\scriptsize, text=black!70, align=center},
  arr/.style={->, >=stealth, semithick, black!55},
  plabel/.style={font=\footnotesize, text=black!70, above=1pt},
  edg/.style={semithick, black!45, rounded corners=1.5pt},
]
\def\xsrc{0}       \def\xast{5.46}   \def\xins{11.32}
\def\xgapl{1.30}   \def\xgapr{1.49}  %
\def\ynote{-1.35}  \def\yhead{2.85}
\def\ins#1{{\color{rucksinsert}#1}}

\node[panel] (src) at (\xsrc,0) {%
  int sum(int n)\\
  \{\\
  \quad int s = 0;\\
  \quad for(int i = 1; i <= n; i++)\\
  \quad \{\\
  \quad\quad s += i;\\
  \quad \}\\
  \quad return s;\\
  \}};

\node[ast]     (fn)  at (\xast,1.25)        {function};
\node[astmark] (for) at (\xast-0.80,0.20)   {for};
\node[ast]     (ret) at (\xast+0.80,0.20)   {return};
\node[ast]     (bdy) at (\xast-0.80,-0.85)  {s += i};
\draw[edg] (fn.south) -- ++(0,-0.32) -| (for.north);
\draw[edg] (fn.south) -- ++(0,-0.32) -| (ret.north);
\draw[edg, black] (for.south) -- (bdy.north);
\node[note, anchor=north] at (\xast-0.80,\ynote) {loop detected};

\node[panel] (ins) at (\xins,0) {%
  int sum(int n)\\
  \{\\
  \quad \ins{unsigned long long loops = 0;}\\
  \quad int s = 0;\\
  \quad for(int i = 1; i <= n; i++)\\
  \quad \{\\
  \quad\quad \ins{++loops;}\\
  \quad\quad s += i;\\
  \quad \}\\
  \quad \ins{report(loops);}\\
  \quad return s;\\
  \}};

\draw[arr] (src.east) -- node[plabel] {parse}  (\xast-\xgapl,0);
\draw[arr] (\xast+\xgapr,0) -- node[plabel] {inject} (ins.west);

\node[head] at (\xsrc,\yhead) {source};
\node[head] at (\xast,\yhead) {syntax tree};
\node[head] at (\xins,\yhead) {instrumented};
\end{tikzpicture}}
\caption{Source instrumentation with \texttt{rucks}. The tool parses the source,
locates loops in the syntax tree, and inserts counter increments into their
bodies. Runtime macros are expanded here into a local counter, an increment,
and a reporting call for readability. Inserted code is shown in orange.}
\label{fig:rucks-instrument}
\end{figure}
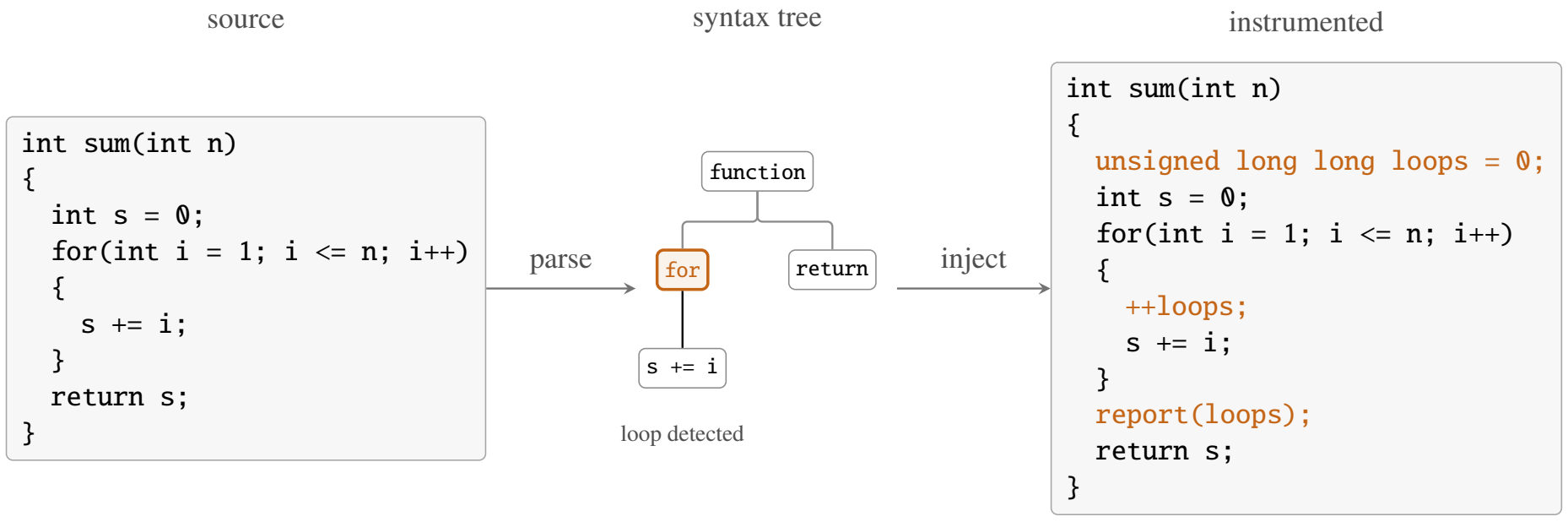

\paragraph{Automatic instrumentation.}
The explicit syntactic structure of loops makes them easy to identify in the
source code of many programming languages, enabling automatic instrumentation.
We implement the counting rule in \texttt{rucks},
an open-source instrumentation
tool. To locate loops in the selected source files, \texttt{rucks}
uses tree-sitter\footnote{\url{https://tree-sitter.github.io/tree-sitter/}},
a parsing library that builds syntax trees for multiple programming languages.
After locating the loops, we insert a counter increment at the beginning of each loop body.
The transformed source is then compiled
using the solver's existing build process. Developers therefore do not need to
maintain counters in the solver's source code. Figure~\ref{fig:rucks-instrument}
illustrates this transformation.

To limit instrumentation overhead, we keep a separate counter for
each thread in thread-local storage, avoiding synchronization between threads
on every loop iteration. By default, \texttt{rucks} uses \emph{deferred counting}, i.e.,
each instrumented function first accumulates its count in a local variable
and transfers it to the thread's counter when the function exits. This reduces accesses to
thread-local storage and allows the compiler, where possible, to replace
repeated increments with a single update outside the loop. The per-thread
counters are combined when the total count is reported.

\section{Tracking accuracy and overhead}
\label{short:experiments}

This section addresses the first two research questions posed in
Section~\ref{short:intro}. We examine how well loop counts track running-time
differences within and between solvers, and how much overhead collecting them adds.

\subsection{Experimental setup}
\label{sec:experimental-setup}

We run all experiments on machines
with two Intel Xeon Gold 6338 processors,
32 physical cores per socket (64 in total), and 1~TB of RAM. We refer to exclusive
runs with the processor frequency fixed at 1.9~GHz as the \emph{controlled setting}.
Exclusive execution limits interference from other jobs, while fixing the
processor frequency at 1.9~GHz reduces timing variation and the risk of
temperature-induced throttling.
Counts are collected from instrumented builds, while reference solving times
come from uninstrumented builds of the same solver revision and configuration
run in this setting.
Corresponding instrumented and reference runs use the same random seed.
The tracking experiments use one solver thread, with one search worker for
CP-SAT. BLAS and OpenMP libraries are restricted to one thread.

The LP experiments cover SoPlex 8.0.2~\cite{hojnySCIPOptimizationSuite2025},
Clp 1.17.11~\cite{clp}, and HiGHS
1.15.1~\cite{huangfuParallelizingDualRevised2018} using dual simplex,
and HiGHS HiPo, Clp barrier, and
Clarabel~\cite{Clarabel_2024} using interior-point methods. The MIP experiments
cover SCIP 10.0.2~\cite{hojnySCIPOptimizationSuite2025}, HiGHS 1.15.1,
CBC 2.10.13~\cite{cbc}, and OR-Tools CP-SAT
9.15~\cite{perronCPSATLP2023}.
We also include Xpress 9.8.1~\cite{xpress} as a commercial reference for both
problem classes, using its simplex and barrier methods for LP, and evaluate
its native measure of computational work, reported as \emph{Xpress work units}.
We collect loop counts from selected solver components and dependencies.
External libraries and some bundled components remain outside the
instrumentation.

The MIP studies draw from 270 MIPLIB
2017~\cite{gleixnerMIPLIB2017Datadriven2021} instances classified as
\emph{benchmark-suitable} during the MIPLIB selection process and solved by
uninstrumented SCIP within one hour in the controlled setting, which we call the
\emph{SCIP-solvable set}. We use SCIP as an initial filter to limit the number
of runs across the broad range of solvers, since the final comparison
requires instances solved by every solver.

\paragraph{Measuring tracking accuracy.}
For a given solver and a set of instances $I$, let $t_i>0$ be the
uninstrumented reference solving time on instance $i\in I$ and $w_i>0$ the
work measured in the corresponding instrumented run. The ratio $c_i=t_i/w_i$ describes the
time per unit of measured work. If running time is proportional to measured
work, this ratio is constant across instances.
We summarize its variation using the \emph{sample geometric standard deviation} (GSD).
Writing $n=|I|\geq2$, define the geometric mean of these ratios as
\[
  \GM(c) \define
  \exp\!\left(\frac{1}{n}\sum_{i\in I}\log c_i\right).
\]
Then
\[
  \GSD(c) \define
  \exp\!\left(
    \sqrt{\frac{1}{n-1}\sum_{i\in I}
      \left(\log\frac{c_i}{\GM(c)}\right)^2}
  \right).
\]
The GSD measures multiplicative variation in time per unit of work, matching
our interest in proportional tracking across instances. Multiplying all
time-to-work ratios by the same constant leaves the GSD unchanged, so the
comparison does not depend on the units of the work measure or its overall
rate relative to running time. This allows us to compare counters with
different units on the same basis. A GSD of 1 indicates perfect
proportionality, and lower values indicate closer proportional tracking.
A GSD of 1.5 means that one standard deviation on the logarithmic scale
corresponds to a factor of 1.5 above or below the geometric mean.

\subsection{Tracking across instances}
We assess how closely loop counts track running-time differences across
instances for a given solver. We compare them with conventional counters and
native work measures where available, examining how consistently each remains
proportional to running time.

We evaluate tracking on runs that did not time out, so that measured work and
reference time both cover the full solve. We exclude reference solves shorter
than 0.5 seconds to limit the influence of timing resolution.
Runs with zero counts for any of the tested measures are excluded because
the corresponding time-to-work ratios are undefined.

\paragraph{MIP instances.}
For MIP, we report results on each solver's instance set from the SCIP-solvable
set satisfying these conditions and on a common instance set of 54 instances
satisfying them for SCIP, HiGHS, CBC, CP-SAT, and Xpress.
The solver-specific instance sets retain broader coverage, while the common
instance set allows comparison on the same instances.

\paragraph{LP instances.}
For LP, we use \LPInstanceN{} continuous relaxations of
benchmark-suitable MIPLIB 2017 instances that
are solved to optimality by all three simplex solvers within 300 seconds and
satisfy the minimum reference-time requirement of 0.5 seconds across all tested
LP solvers. This time threshold reduces the influence
of startup and input processing. We also report results on the \LPCommonInstanceN{} instances
solved by all tested LP solvers.

\begin{table}[!t]
\caption{GSD of time-to-work ratios within each solver. The lowest GSD for each sample in each row is bold. Here $n$ is the loop count sample size, or the
native-work sample size for Xpress. Entries show own/common sample
values, with common intersections of 42 LP and 54 MIP instances. For LP, an instance with a zero count for a work measure is excluded from that measure's GSD, but retained for measures with positive counts. Native measures are deterministic time
for SCIP and CP-SAT and work units for Xpress.
MIP iterations are total LP
iterations. CP-SAT uses converted models and reports branches in the node
column. Its LP-iteration count is unavailable.}
\label{tab:within-solver-gsd}
\begin{minipage}[t]{\textwidth}
\centering
\textbf{LP}\par\smallskip
\footnotesize
\setlength{\tabcolsep}{4pt}
\renewcommand{\arraystretch}{1.2}
\begin{tabular}{@{}lrrrr@{}}
\toprule
Solver & \multicolumn{1}{c}{$n$} & \multicolumn{1}{c}{Loop count} & \multicolumn{1}{c}{Iterations} & \multicolumn{1}{c}{Native measure} \\
\midrule
\LPTableRows
\bottomrule
\end{tabular}
\end{minipage}\par\medskip
\begin{minipage}[t]{\textwidth}
\centering
\textbf{MIP}\par\smallskip
\footnotesize
\setlength{\tabcolsep}{4pt}
\renewcommand{\arraystretch}{1.2}
\begin{tabular}{@{}lrrrrr@{}}
\toprule
Solver & \multicolumn{1}{c}{$n$} & \multicolumn{1}{c}{Loop count} & \multicolumn{1}{c}{LP iterations} & \multicolumn{1}{c}{Nodes} & \multicolumn{1}{c}{Native measure} \\
\midrule
\MIPPairedTableRows
\bottomrule
\end{tabular}
\end{minipage}
\end{table}

\paragraph{Results.}
Table~\ref{tab:within-solver-gsd} summarizes the within-solver results.
Loop counts give the lowest GSD among the reported measures for every
open-source LP configuration, ranging from \LPWithinLoopGSDMin{} to
\LPWithinLoopGSDMax{}. On the common \LPCommonInstanceN{}-instance sample,
loop count GSDs range from \LPWithinCommonLoopGSDMin{} to
\LPWithinCommonLoopGSDMax{} and remain the
lowest for every open-source configuration. For MIP and CP-SAT, loop count GSDs range from
1.267 to 1.502 and are the lowest among the reported measures for each
open-source solver. The same conclusion holds on the common 54-instance
sample, with loop count GSDs ranging from 1.249 to 1.542. Node counts show the largest variation in the MIP
experiments.

The native deterministic-time measures in SCIP and CP-SAT provide a further
baseline beyond individual operation counts.
SCIP calls its native work measure \emph{deterministic time}. In the tested
implementation, it combines fixed-weight counts of primal and dual resolving
LP iterations, bound changes generated in probing mode, and stopping-condition
checks. Probing mode is used internally by heuristics. The weighted sum
is scaled by the number of active nonzeros in the presolved
problem~\cite{scip-deterministic-time}.
CP-SAT likewise reports accumulated deterministic time from its solver
components~\cite{cp-sat-solver-time}. Its SAT component uses fixed-weight
counts of Boolean assignments, inspections of binary implications, clauses
and literals, and pseudo-Boolean constraint lookups and threshold
updates~\cite{cp-sat-deterministic-time}.

Loop counts also track time
more closely than these weighted measures: the own-sample GSDs are 1.497
versus 4.347 for SCIP and 1.447 versus 2.276 for CP-SAT. SCIP's native measure
comes from a separate run of the same configuration, with node and
LP-iteration counts matching the reference run on every retained instance.
SCIP's native deterministic time also shows greater variation than
LP-iteration counts on both samples. This suggests that fixed operation
weights may need recalibration as the solver and workload evolve.
Xpress work units provide a commercial reference, with a MIP GSD of 1.415
and LP GSDs of
\LPXpressSimplexNativeGSD{} for simplex and
\LPXpressBarrierNativeGSD{} for barrier solves. These GSDs quantify how
closely Xpress's work units track its running times.
On the common LP sample, iterations track time
more closely than native work units for Xpress barrier. These comparisons
do not compare the numerical units of its
measure with loop counts.
For MIP, automatically collected loop counts achieve GSDs comparable to
Xpress's native work units, without selecting solver-specific operations or
tuning their weights.

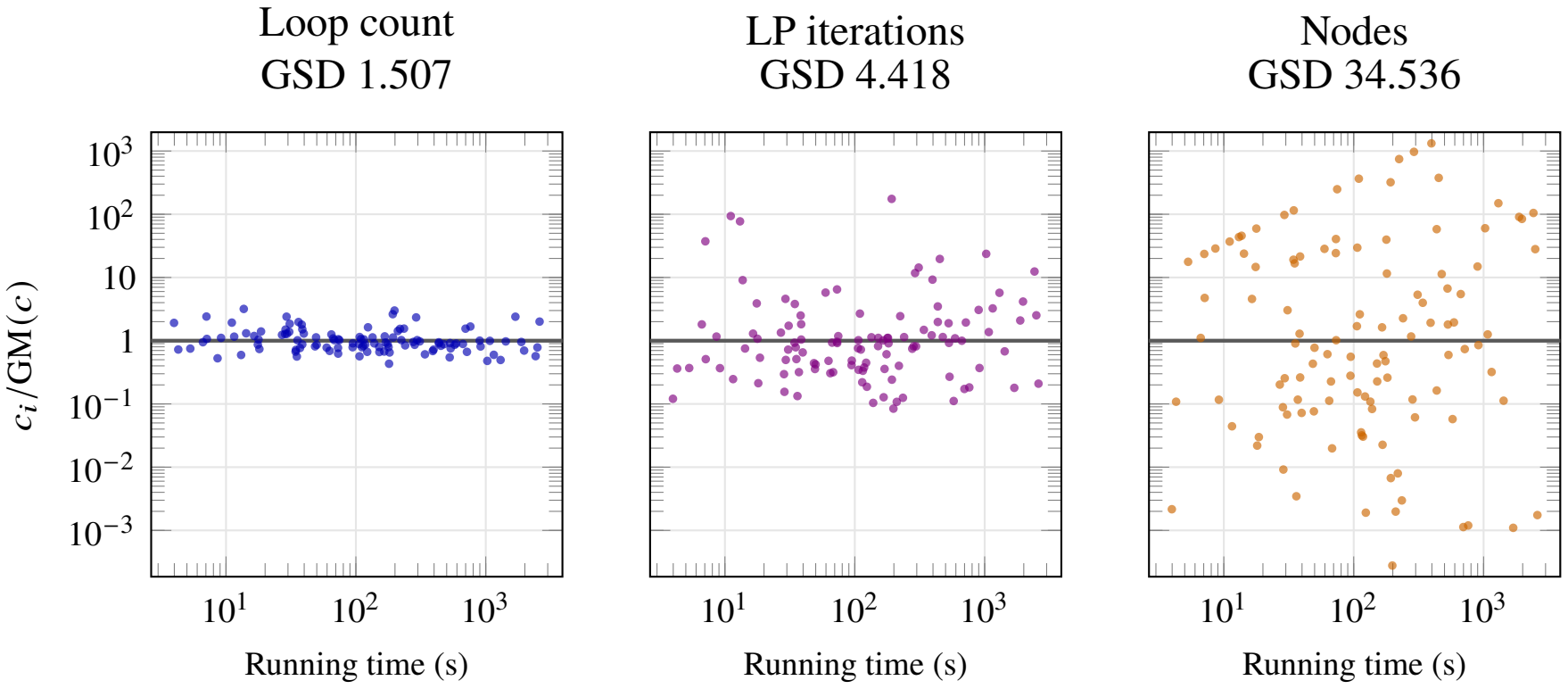
\begin{figure}[!t]
\centering
\newcommand{\ScipScatterN}{112}
\begin{tikzpicture}
\begin{groupplot}[
  group style={group size=3 by 1, horizontal sep=0.65cm,
    ylabels at=edge left, yticklabels at=edge left},
  width=0.25\textwidth, height=0.27\textwidth,
  scale only axis, xmode=log, ymode=log,
  ytick={0.001,0.01,0.1,1,10,100,1000},
  yticklabels={$10^{-3}$,$10^{-2}$,$10^{-1}$,$1$,$10$,$10^2$,$10^3$},
  log number format code/.code={\ifdim#1pt=0pt $1$\else\pgfmathparse{#1/ln(10)}$10^{\pgfmathprintnumber[precision=0]{\pgfmathresult}}$\fi},
  tick label style={font=\scriptsize},
  label style={font=\scriptsize}, title style={font=\small},
  xlabel={Running time (s)}, ylabel={$c_i/\GM(c)$},
  grid=major, grid style={gray!20},
  xmin=2.653333333, xmax=3893.91,
  ymin=0.000185205191, ymax=1983.092549,
]
\nextgroupplot[title={\shortstack{Loop count\\GSD 1.507}}]
\addplot[no marks, thick, black!65] coordinates {(2.653333333,1) (3893.91,1)};
\addplot[only marks, mark=*, mark size=0.7pt, blue!70!black, opacity=0.65] coordinates {
(2595.94,2.0047808)
(2499.04,0.7835775848)
(2419.35,0.5697283089)
(1973.96,0.6977102253)
(1878.78,0.954443259)
(1691.26,2.395723472)
(1425.87,0.9743930166)
(1299.99,0.4954619148)
(1152.9,0.5979980472)
(1075.72,0.9950175899)
(1027.32,0.4794026941)
(912.2,0.8105319017)
(898.49,1.002412659)
(761.42,1.675220769)
(716.2,0.6663167895)
(698.46,1.55092014)
(667.14,0.8880367876)
(591.42,0.9043876211)
(577.14,0.8612647074)
(536.63,0.756542589)
(531.02,0.916715808)
(527.42,0.5450082996)
(475.91,0.8788327175)
(451.42,0.831184491)
(435.67,0.9047072926)
(435.44,0.9432087077)
(396.58,0.7227625447)
(390.85,0.6862402466)
(340.12,0.6087232109)
(310.45,0.9752750478)
(296.43,1.020938663)
(291.09,2.335581687)
(283.71,0.8608763481)
(276.8,0.9557179282)
(239.69,0.843512752)
(234.76,1.553351417)
(223.76,1.022397469)
(218.57,1.539439283)
(210.43,1.424354455)
(198.32,3.000393382)
(193.1,1.123708756)
(192.3,2.626073503)
(181.83,0.651736362)
(180.07,0.4322401613)
(178.39,0.7917537907)
(175.53,0.885060148)
(169.5,0.9328400828)
(166.78,1.170472209)
(165.34,0.6738326153)
(151.69,0.6623059509)
(151.13,0.7961038592)
(138.53,0.9070769441)
(134.32,1.128504161)
(123.93,1.629115531)
(122.23,0.6669009043)
(117.97,0.8678227808)
(115.38,1.047411215)
(114.07,0.8293308754)
(111.38,0.7884143645)
(109.51,1.062906066)
(106.9,1.14325853)
(106.61,0.5668222482)
(105.84,0.8876522832)
(94.77,0.9090457687)
(94.36,0.7881127052)
(74.6,1.022354901)
(73.23,1.054976399)
(73,0.6246373945)
(72.84,0.7701439317)
(68.17,1.020913483)
(66.87,1.086767577)
(64.79,1.256248666)
(62.77,0.6898209973)
(59.55,0.777361869)
(49.91,0.8613887636)
(49.37,1.129501078)
(48.48,0.8135486152)
(39.72,1.295885696)
(38.69,1.513881508)
(38.66,0.8743557714)
(38.29,1.794973101)
(37.13,0.7653434216)
(36.18,1.974006047)
(35.52,1.014847404)
(35.11,0.5617381104)
(34.54,0.7173759149)
(34.35,0.6713971896)
(30.95,1.848606948)
(30.69,1.379438627)
(29.43,1.282794499)
(29.25,2.398978506)
(28.73,1.49976536)
(28.51,1.277992498)
(26.98,1.236734124)
(18.61,1.399133914)
(18.07,0.7388423038)
(17.8,1.044486999)
(17.58,0.8678529886)
(16.47,1.187062649)
(14.29,1.309970343)
(13.7,3.180663638)
(13.07,0.5945284452)
(11.56,1.159033314)
(11.09,1.931265976)
(9.16,1.108350526)
(8.61,0.5271789028)
(7.12,1.067261841)
(7.07,2.409954652)
(6.64,0.9464929596)
(5.31,0.7499689542)
(4.29,0.7254350326)
(3.98,1.913309014)
};
\nextgroupplot[title={\shortstack{LP iterations\\GSD 4.418}}]
\addplot[no marks, thick, black!65] coordinates {(2.653333333,1) (3893.91,1)};
\addplot[only marks, mark=*, mark size=0.7pt, violet, opacity=0.65] coordinates {
(2595.94,0.2091561626)
(2499.04,2.521163317)
(2419.35,12.42743942)
(1973.96,4.157877979)
(1878.78,2.087889736)
(1691.26,0.1795743473)
(1425.87,0.6785466857)
(1299.99,5.72181633)
(1152.9,3.243712187)
(1075.72,1.369326176)
(1027.32,23.63673361)
(912.2,0.3697961119)
(898.49,3.066635875)
(761.42,0.1825555243)
(716.2,1.940393827)
(698.46,0.172459512)
(667.14,0.9987800824)
(591.42,1.091220948)
(577.14,0.1112256624)
(536.63,0.2689909468)
(531.02,0.9226484193)
(527.42,1.889314505)
(475.91,1.143012345)
(451.42,19.63775582)
(435.67,1.976783304)
(435.44,3.48325244)
(396.58,9.239627252)
(390.85,1.217480526)
(340.12,1.482865984)
(310.45,14.32988289)
(296.43,0.8142549763)
(291.09,11.7504611)
(283.71,0.8156177865)
(276.8,0.7466376237)
(239.69,1.140694692)
(234.76,0.1250008777)
(223.76,2.444025862)
(218.57,0.4008294562)
(210.43,0.1077901963)
(198.32,0.08415346875)
(193.1,0.241869937)
(192.3,174.976244)
(181.83,0.9091517645)
(180.07,1.10969897)
(178.39,1.101399576)
(175.53,0.6105322205)
(169.5,0.3575763468)
(166.78,0.1274753369)
(165.34,1.010388476)
(151.69,1.108315425)
(151.13,0.8210730157)
(138.53,0.1038458493)
(134.32,1.133080839)
(123.93,0.1868673772)
(122.23,0.4476958538)
(117.97,0.3766678442)
(115.38,0.3343845108)
(114.07,0.2200457126)
(111.38,0.7237697621)
(109.51,2.681498925)
(106.9,0.3463008801)
(106.61,1.017742868)
(105.84,0.759603968)
(94.77,0.4840738864)
(94.36,0.4106801988)
(74.6,1.181609172)
(73.23,0.9181740406)
(73,6.47185019)
(72.84,0.9606115024)
(68.17,0.3171358248)
(66.87,0.9317113767)
(64.79,0.3061923962)
(62.77,0.4804188835)
(59.55,5.764196563)
(49.91,0.4216483261)
(49.37,0.356758853)
(48.48,0.4415397005)
(39.72,0.6524312602)
(38.69,1.04171684)
(38.66,1.821932229)
(38.29,2.503158211)
(37.13,0.3181690779)
(36.18,0.1331356043)
(35.52,0.5119361197)
(35.11,0.7862114315)
(34.54,3.806021957)
(34.35,0.9295764897)
(30.95,1.724116199)
(30.69,0.7227412308)
(29.43,0.4965019361)
(29.25,4.587421027)
(28.73,0.1553568097)
(28.51,0.2956109833)
(26.98,1.341215634)
(18.61,0.5375063869)
(18.07,0.2126754307)
(17.8,1.073784938)
(17.58,3.890587567)
(16.47,1.293878571)
(14.29,0.7526486835)
(13.7,9.069594827)
(13.07,77.17690031)
(11.56,0.2468360255)
(11.09,93.6438645)
(9.16,0.367784699)
(8.61,1.162500254)
(7.12,0.5104535463)
(7.07,37.31188695)
(6.64,1.810692809)
(5.31,0.3696269261)
(4.29,0.363227946)
(3.98,0.1206544329)
};
\nextgroupplot[title={\shortstack{Nodes\\GSD 34.536}}]
\addplot[no marks, thick, black!65] coordinates {(2.653333333,1) (3893.91,1)};
\addplot[only marks, mark=*, mark size=0.7pt, orange!80!black, opacity=0.65] coordinates {
(2595.94,0.001746024593)
(2499.04,28.05031054)
(2419.35,104.7439364)
(1973.96,84.36545646)
(1878.78,90.77113231)
(1691.26,0.001097475738)
(1425.87,0.112460348)
(1299.99,149.4386478)
(1152.9,0.3199877757)
(1075.72,1.256951113)
(1027.32,60.08302677)
(912.2,0.8508567237)
(898.49,14.90177857)
(761.42,0.001195854283)
(716.2,0.7369028257)
(698.46,0.001128942067)
(667.14,5.464412634)
(591.42,1.946289667)
(577.14,0.05753893207)
(536.63,0.5951232085)
(531.02,1.802686913)
(527.42,6.685313246)
(475.91,11.33229079)
(451.42,376.2198626)
(435.67,0.1630598801)
(435.44,58.06430445)
(396.58,1322.0617)
(390.85,1.921769683)
(340.12,3.97839798)
(310.45,5.334710416)
(296.43,0.06130628137)
(291.09,970.3942209)
(283.71,0.1176797104)
(276.8,1.166569232)
(239.69,2.263581445)
(234.76,0.002976878009)
(223.76,745.939094)
(218.57,0.007969695864)
(210.43,0.001983205538)
(198.32,0.0002778077864)
(193.1,0.006716776781)
(192.3,320.5311221)
(181.83,0.2604894092)
(180.07,11.5440696)
(178.39,39.64607168)
(175.53,0.4738111871)
(169.5,0.5923006963)
(166.78,0.02257816517)
(165.34,1.625919915)
(151.69,0.2269669806)
(151.13,0.4354499437)
(138.53,0.08319429048)
(134.32,0.1086573187)
(123.93,0.001906392852)
(122.23,0.1311889559)
(117.97,0.03038253386)
(115.38,0.03181976725)
(114.07,0.03551935885)
(111.38,2.614807877)
(109.51,365.0687799)
(106.9,0.1519044906)
(106.61,29.61676454)
(105.84,1.696318551)
(94.77,0.5571969585)
(94.36,0.2791161278)
(74.6,248.6908134)
(73.23,1.017182097)
(73,40.5594937)
(72.84,24.28235771)
(68.17,0.01982685385)
(66.87,0.2265463869)
(64.79,0.1123180645)
(62.77,0.6118527805)
(59.55,28.35989648)
(49.91,0.7738735892)
(49.37,0.07630164437)
(48.48,0.4321275191)
(39.72,0.07212029232)
(38.69,0.2621528251)
(38.66,21.47986338)
(38.29,1.289350779)
(37.13,0.116882611)
(36.18,0.003464260996)
(35.52,0.903904559)
(35.11,16.72067112)
(34.54,115.1445133)
(34.35,19.08518642)
(30.95,3.034608372)
(30.69,0.06793488302)
(29.43,0.2548299376)
(29.25,97.50946773)
(28.73,0.009166041351)
(28.51,0.0885764786)
(26.98,0.2021170029)
(18.61,0.02989848534)
(18.07,0.02192109981)
(17.8,59.33909489)
(17.58,14.65142259)
(16.47,4.575444255)
(14.29,23.81897938)
(13.7,45.67110112)
(13.07,43.5708972)
(11.56,0.04429548863)
(11.09,36.97025631)
(9.16,0.1165507568)
(8.61,28.70278691)
(7.12,4.747127591)
(7.07,23.56895511)
(6.64,1.106774129)
(5.31,17.70171876)
(4.29,0.108343853)
(3.98,0.002159497872)
};
\end{groupplot}
\end{tikzpicture}
\caption{Normalized time per unit of work for SCIP on \ScipScatterN{} common
instances with positive values for all three measures. Each panel plots
$r_i=c_i/\GM(c)$ against running time, with $c_i=t_i/w_i$ computed for the
indicated measure. Both axes are logarithmic and have identical limits across
panels. The horizontal line at 1 represents the proportional reference
$t_i=\GM(c)w_i$. Vertical values are unchanged by rescaling time or work.
Unlabeled ticks between
successive powers of ten mark multiples 2 through 9 of the lower power.}
\label{fig:scip-scatter}
\end{figure}

To compare the spread of time-to-work ratios visually, we normalize the time
per unit of work by its geometric mean,
\[
  r_i=\frac{c_i}{\GM(c)}=\frac{t_i/w_i}{\GM(c)}.
\]
Normalization removes dependence
on the units of time and work without changing the GSD.
Figure~\ref{fig:scip-scatter} plots these normalized ratios against running
time for SCIP on the 112 instances from the cross-solver instance set with positive values for all three
plotted measures. All three panels use the same axes, so their vertical spreads are
directly comparable. Loop count ratios cluster much more closely around 1
than LP-iteration or node-count ratios.

\subsection{Tracking across random seeds}
We also assess how closely work measures track running-time differences
across random seeds for a fixed solver and instance. We run SCIP with five
seeds on each of the 113 MIP instances, using one reference run and one
instrumented run per seed. We retain 106 instances for which all five seeds finish
within one hour, and all compared counters are positive.
For each instance, we compute the sample GSD of the five time-to-work
ratios $c_{i,s}=t_{i,s}/w_{i,s}$ using the definition above. We report the geometric mean and maximum
of these per-instance GSDs. The geometric mean gives every instance equal
weight.

\begin{table}[!htbp]
\centering
\caption{Per-instance sample GSDs across five SCIP seeds on 106 instances.
The geometric mean summarizes the per-instance GSDs, and the maximum shows the
largest observed value. Lower values indicate closer proportional tracking.}
\label{tab:seed-tracking-gsd}
\begin{tabular}{@{}lrr@{}}
\toprule
Work measure & Geometric mean & Maximum \\
\midrule
Loop count & \textbf{1.059} & \textbf{1.424} \\
LP iterations & 1.137 & 1.720 \\
Native deterministic work & 1.246 & 4.699 \\
Nodes & 1.508 & 10.425 \\
\bottomrule
\end{tabular}
\end{table}

Table~\ref{tab:seed-tracking-gsd} shows that loop counts track runtime
differences across seeds more closely than the other measures on this
sample. Their geometric mean per-instance GSD is 1.059, and even the largest
per-instance value, 1.424, is lower than the maximum for the other measures.
The smaller variation than in the across-instance study supports the
interpretation that operation costs are more stable across runs on the same
model. The two studies use different instance sets and GSD
summaries, so their values are not directly comparable. Together, they show
that loop counts track both differences between models and changes in
search effort on the same model.

\subsection{Instrumentation overhead}
We estimate overhead using one instrumented run in the controlled setting
per solver and instance. For each solver configuration, let $I$ be the set
of instances. Using the archived uninstrumented reference time, we compute the
solving-time ratio for each pair and aggregate overhead as
\[
  \rho_i = \frac{t_i^{\mathrm{inst}}}{t_i^{\mathrm{ref}}}\quad(i\in I),
  \qquad
  \text{overhead} = 100\bigl(\GM(\rho)-1\bigr)\%.
\]
The MIP study
uses the common 113-instance evaluation set, with CP-SAT evaluated on its
own 126-instance tracking set. The LP overhead study uses a separate
97-instance common matched set across all six configurations. All retained
LP runs match their reference iteration counts and objectives.
Aggregate overhead ranges from \SI{2.2}{\percent} to \SI{3.3}{\percent} for MIP and approximately
\SIrange{0}{5}{\percent} for LP.
Small negative overhead estimates may reflect timing variation or
instrumentation-induced changes in code generation and layout. Our experiment
does not distinguish these effects.

\subsection{Cross-solver tracking}

For LP, each solver pair is compared on the instances solved by both solvers.
For MIP, we compare SCIP, HiGHS, and CBC on the 113 instances solved by all
four solvers, including Xpress.
CP-SAT is excluded from cross-solver comparisons because models with continuous
variables require conversion.
We ask two questions: do work-count ratios track running-time ratios across
instances, and does choosing the solver with the smaller count identify the
faster solver? The first concerns proportional tracking. The second concerns
the running-time penalty when the count favors the slower solver.
For solvers $A$ and $B$ on the same instance, we define
\[
  q_i=\frac{t_i^A/t_i^B}{w_i^A/w_i^B}
      =\frac{c_i^A}{c_i^B},
  \qquad q=(q_1,\dots,q_n).
\]
A value of $q_i=1$ means that the running-time and work-count ratios agree
on instance $i$. A value of $q_i=2$ means that solver $A$ takes twice as much
time per unit of work as solver $B$ on that instance.
The GSD describes how consistently work-count ratios track running-time
ratios across instances, independently of a constant multiplicative offset.
A GSD of 1 alone does not imply agreement: if $q_i=2$ on every instance,
the GSD is 1 but $\GM(q)=2$.

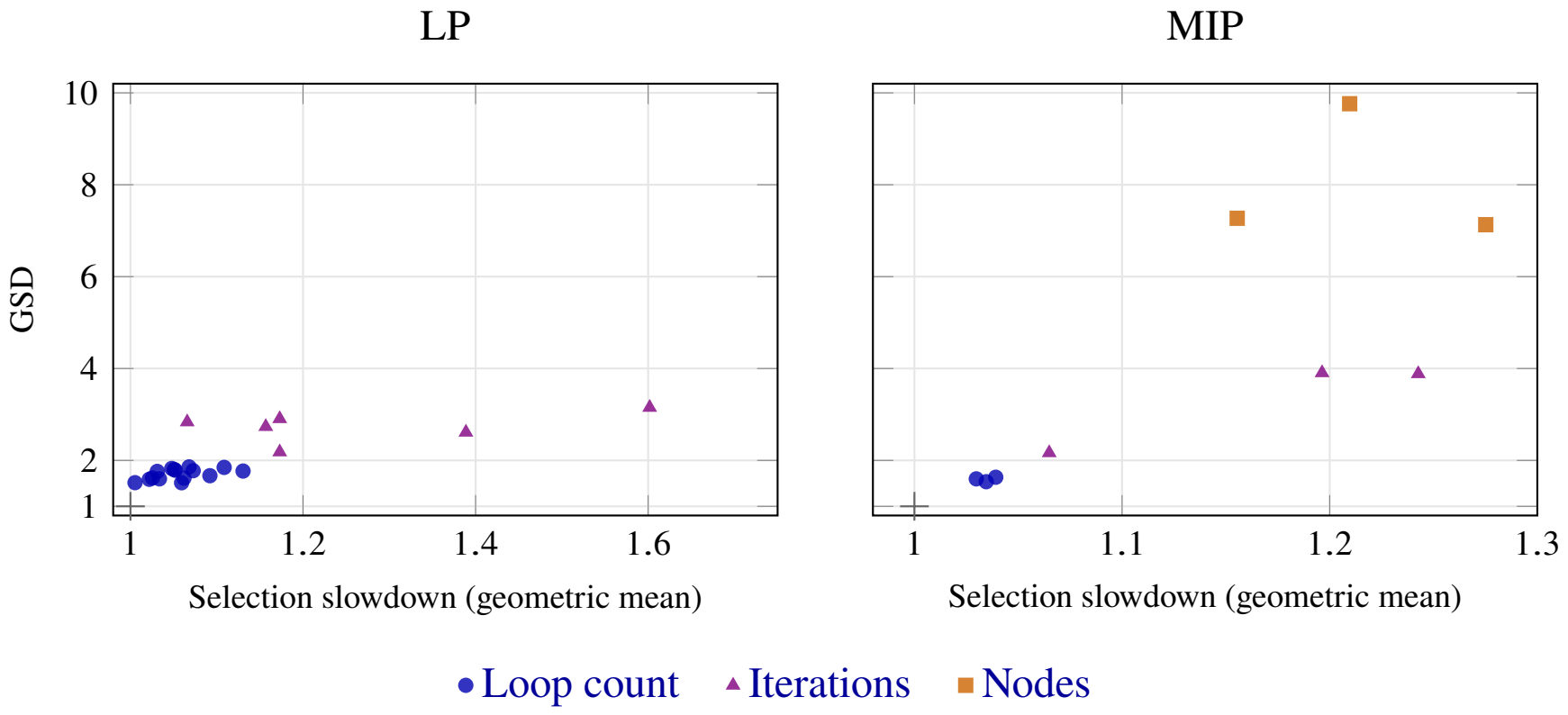
\begin{figure}[!tbp]
\centering
\newcommand{\CrossSummaryLPPairN}{15}
\newcommand{\CrossSummaryLPIterationPairN}{6}
\newcommand{\CrossSummaryMIPPairN}{3}
\begin{tikzpicture}
\begin{groupplot}[
  group style={group size=2 by 1, horizontal sep=0.7cm,
    ylabels at=edge left, yticklabels at=edge left},
  width=0.40\textwidth, height=0.26\textwidth, scale only axis,
  xmin=0.98, xmax=1.75, ymin=0.8, ymax=10.2,
  xtick={1,1.2,1.4,1.6}, ytick={1,2,4,6,8,10},
  xlabel={Selection slowdown (geometric mean)}, ylabel={GSD},
  tick label style={font=\scriptsize},
  label style={font=\scriptsize}, title style={font=\small},
  grid=major, grid style={gray!20},
  legend style={font=\footnotesize, draw=none, at={(0.5,-0.28)},
    anchor=north, legend columns=3, /tikz/every even column/.append style={column sep=8pt}},
]
\nextgroupplot[title={LP}, xmax=1.75]
\addplot[only marks, mark=+, mark size=3pt, black!60, forget plot] coordinates {(1,1)};
\addplot[only marks, mark=*, mark size=1.4pt, blue!70!black, opacity=0.8] coordinates {
(1.0679556,1.8580635)
(1.0921035,1.6663365)
(1.0518108,1.7861524)
(1.1086125,1.8467244)
(1.0310704,1.7601041)
(1.0255999,1.618552)
(1.1304924,1.7674749)
(1.0620354,1.6142454)
(1.0053015,1.5147546)
(1.0507883,1.8010268)
(1.0592804,1.512575)
(1.0218507,1.5880657)
(1.0479004,1.8244421)
(1.0727249,1.7755237)
(1.0336105,1.5978151)
};
\addplot[only marks, mark=triangle*, mark size=1.4pt, violet, opacity=0.8] coordinates {
(1.1568392,2.7342591)
(1.3887888,2.6109905)
(1.1730121,2.181892)
(1.0657824,2.8357767)
(1.6017556,3.1514659)
(1.1730049,2.9055824)
};
\nextgroupplot[title={MIP}, xmax=1.3, xtick={1,1.1,1.2,1.3}, legend to name=cross-solver-summary-legend]
\addplot[only marks, mark=+, mark size=3pt, black!60, forget plot] coordinates {(1,1)};
\addplot[only marks, mark=*, mark size=1.4pt, blue!70!black, opacity=0.8] coordinates {
(1.0297971,1.5974167)
(1.034574,1.5355572)
(1.0391624,1.6327829)
};
\addlegendentry{Loop count}
\addplot[only marks, mark=triangle*, mark size=1.4pt, violet, opacity=0.8] coordinates {
(1.2426516,3.884595)
(1.1963192,3.9053644)
(1.0649112,2.1639864)
};
\addlegendentry{Iterations}
\addplot[only marks, mark=square*, mark size=1.4pt, orange!80!black, opacity=0.8] coordinates {
(1.209619,9.7636732)
(1.2751644,7.1300461)
(1.1554564,7.2700278)
};
\addlegendentry{Nodes}
\end{groupplot}
\end{tikzpicture}
\par\smallskip\ref{cross-solver-summary-legend}
\caption{Cross-solver tracking summarized by selection slowdown and GSD. Each point represents one solver pair and work measure. Both panels use linear axes with a shared GSD range and different slowdown ranges. LP loop counts cover all \CrossSummaryLPPairN{} pairs. Iteration counts cover only the \CrossSummaryLPIterationPairN{} pairs within the same algorithm family. The MIP panel covers the \CrossSummaryMIPPairN{} pairs formed by SCIP, HiGHS, and CBC.}
\label{fig:cross-solver-summary}
\end{figure}

To assess whether counts identify the faster solver, we also measure the
slowdown incurred by choosing the solver with the smaller count. Let $C_i$
be that solver and define
\[
  s_i=\frac{t_i^{C_i}}{\min\{t_i^A,t_i^B\}}.
\]
A correct choice gives $s_i=1$. Choosing a solver that takes twice as long
gives $s_i=2$. We report $\GM(s)$ and the percentage of correct choices.
Equal counts express no preference and are excluded from both selection
statistics. Equal measured times make either choice correct. These are
retrospective comparisons using the measured counts. Unlike the GSD,
selection slowdown penalizes predicting the wrong winner according to the
resulting loss in running time.
Figure~\ref{fig:cross-solver-summary} shows selection slowdown and GSD for
each solver pair and work measure. Both metrics are unchanged when the
solver pair is reversed, and values near $(1,1)$ indicate small selection
penalties and consistent proportional tracking. The ranges below summarize
pairwise values, not confidence intervals.

For LP, we compare all 15 pairs of the six open-source configurations,
with \LPCrossInstanceRange{} instances per pair. Loop count GSDs range from
\LPCrossLoopGSDMin{} to \LPCrossLoopGSDMax{}, compared with iteration-count
GSDs of \LPCrossSimplexIterationGSDRange{} for simplex pairs and
\LPCrossBarrierIterationGSDRange{} for interior-point pairs. Choosing by
loop count gives a geometric-mean slowdown of \LPCrossSlowdownRange{} and
selects the faster solver on
\SIrange{\LPCrossCorrectPctMin}{\LPCrossCorrectPctMax}{\percent} of instances.
Loop counts also support comparisons across algorithm families. For the nine
simplex--interior-point pairs, choosing by loop count gives geometric-mean
slowdowns of \LPCrossMixedSlowdownRange{}. We do not compare raw iteration
counts between these families, since simplex and interior-point iterations
represent different operations.

\begin{figure}[tbp]
\centering
\input{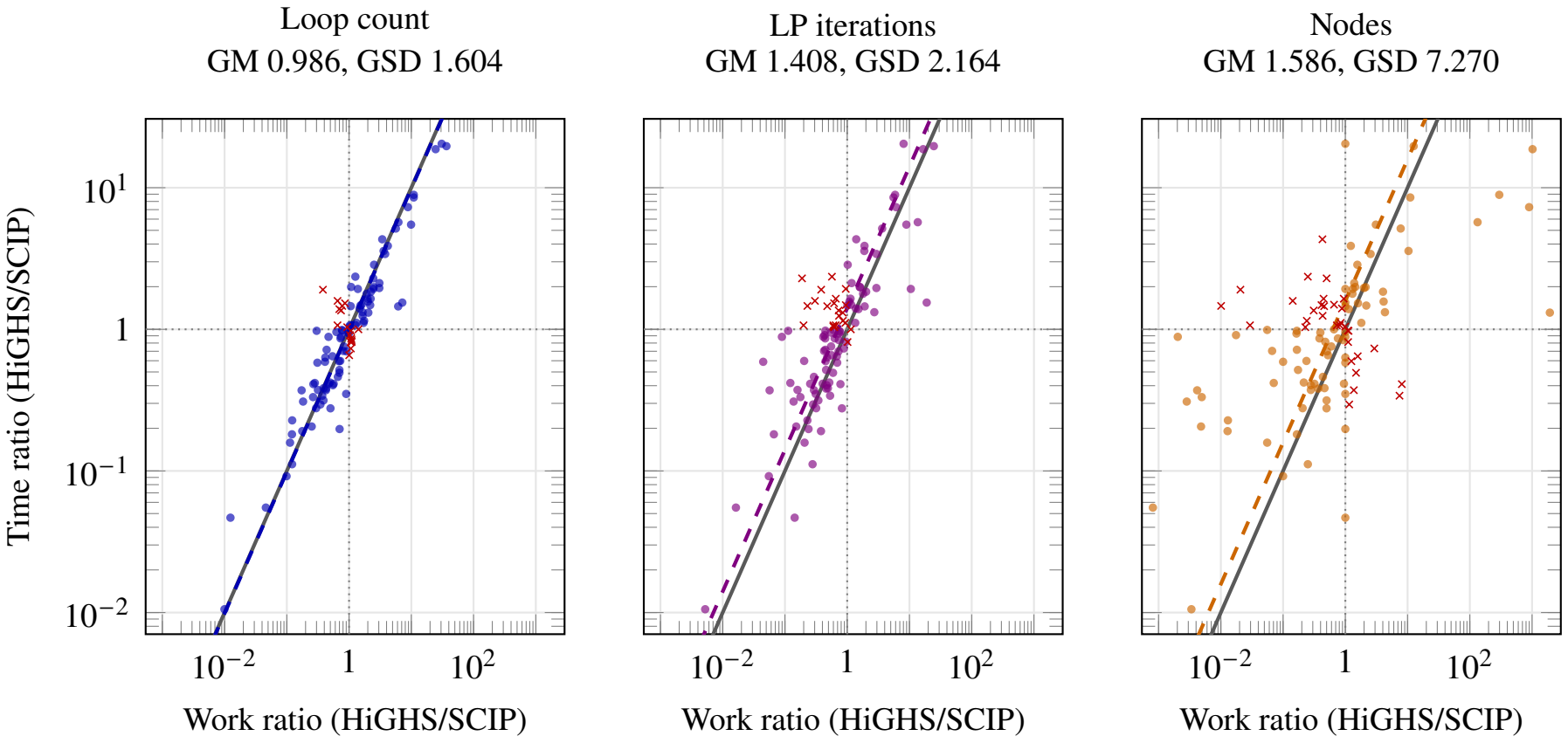}
\caption{HiGHS/SCIP running-time ratios against work-count ratios on \MIPRatioScatterN{} MIP instances with positive counts for all three measures in both solvers, common to all panels. Both axes are logarithmic and share limits across panels. Values above 1 indicate more work or longer running time for HiGHS. Solid gray lines show $y=x$. Dashed colored lines show $y=\GM(q)x$. Dotted lines mark ratios of 1. Red crosses indicate direction disagreements, $(x-1)(y-1)<0$. Circles show the remaining instances. Titles report the GM and GSD of $q=y/x$ on the plotted sample.}
\label{fig:mip-ratio-scatter}
\end{figure}

For MIP, loop count GSDs range from 1.536 to 1.633, compared with 2.164--3.905 for
LP iterations and 7.130--9.764 for nodes. Choosing by loop count gives a
geometric-mean slowdown of 1.030--1.039 and selects the faster solver on
\SIrange{84.1}{91.2}{\percent} of instances.
Figure~\ref{fig:mip-ratio-scatter} shows that loop count ratios cluster
more closely around $y=\GM(q)x$ than the conventional counters. For loop
counts, $\GM(q)=0.986$, so this line also lies close to the equality line.
Direction disagreements occur on 17 of the 112 plotted instances for loop
counts, compared with 22 for LP iterations and 32 for node counts. Even small
differences near 1 can produce a direction disagreement.

Individual instances can still show substantial disagreement. For HiGHS
versus SCIP, we measure disagreement between work-count and running-time
ratios by
$E_i=\max\{q_i,1/q_i\}$. The largest loop count discrepancy is $E_i=5.01$
on \texttt{blp-ir98}, where HiGHS takes 1.91 times as long as SCIP while
recording 0.38 times as many loop iterations. The largest discrepancies for
LP iterations and nodes are 13.19 on \texttt{nursesched-\allowbreak sprint02} and 1472.18
on \texttt{cbs-cta}, respectively. These cases show that loop counts can
still favor the slower solver, while conventional counters can disagree
with time by much larger factors.

\section{Application: synchronizing concurrent SCIP workers}
\label{sec:concurrent-sync}

Beyond benchmarking, loop counts can serve as a logical clock for
coordinating parallel tasks. Given a deterministic implementation, workers
can use accumulated loop counts to stop at deterministic barriers and
exchange information.
SCIP's concurrent solving framework runs several solver workers on copies
of the same problem~\cite{hojnySCIPOptimizationSuite2025}. In deterministic
mode, synchronization points are determined by a logical clock that
accumulates deterministic work.
Solving and waiting durations, in contrast, are measured in wall-clock time.
If this logical clock tracks wall-clock time inconsistently across workers,
reaching these points can happen
at substantially different wall-clock times, leaving earlier arrivals
waiting for others. A logical clock that tracks wall-clock time more consistently may
therefore reduce synchronization waiting. To address Research
Question~\ref{rq:concurrent}
from the introduction, we replace SCIP's native deterministic-time
measure, described in Section~\ref{short:experiments}, with accumulated loop
counts as the logical clock and evaluate wall-clock solving time and search effort.

Changing the logical clock changes when workers exchange information and
can therefore alter their search paths. Differences in wall-clock solving time can reflect
both changes in search effort and synchronization waiting. We therefore
report wall-clock solving time, synchronization counts, and
waiting time.

With SCIP's native logical clock, each worker accumulates the deterministic
work measure described in Section~\ref{short:experiments}.
At the existing clock-update points, it checks whether the accumulated work
has reached the synchronization threshold. When synchronization is due,
workers exchange information through SCIP's synchronization mechanism and
then continue their searches.

In our variant, accumulated loop counts replace the native work measure.
SCIP's threshold adaptation and information-exchange mechanism remain in
place, with synchronization budgets expressed in loop counts.
A work unit of $10^8$ loops corresponds to roughly
one second of computation. Retaining SCIP's default numerical
synchronization parameter of 10 then gives a budget of $10^9$ loops.

The implementation uses a recent development version of SCIP.
The baseline uses SCIP's native logical clock without loop-count
instrumentation. The loop-based variant uses the same SCIP version with
instrumentation enabled, so its solving times include the cost of collecting
loop counts.

In the controlled setting described in Section~\ref{sec:experimental-setup}, each solve's 32 workers use
one socket's physical cores and local memory. Two instances run concurrently,
one per socket, using all 64 cores while limiting cross-socket memory traffic.
Each setting has one run per instance with a one-hour wall-clock time limit.
We evaluate all three settings on \TerminalCampaignN{} instances.
We exclude an instance if any setting fails solution
validation, reports an objective inconsistent with the reference, or has a
measured CPU frequency more than 5\% from the target 1.9 GHz.
These criteria exclude \TerminalExcludedN{} instances from all settings.
The waiting measurements, search-effort comparison, and figure use the
\ConcN{} retained instances solved by all settings.

On the \ConcFullN{} retained instances (Table~\ref{tab:concurrent-sync}),
assigning 3600 seconds to each
unsolved run (PAR-1) gives geometric-mean penalized runtimes of
\ConcNativePAROneGM{} seconds for the native clock and
\ConcLoopPAROneGM{} seconds for the loop clock, a
\SI{\ConcPAROneReduction}{\percent} reduction. The native clock solves
\ConcNativeSolved{} instances and the loop clock solves \ConcLoopSolved{},
with \ConcNativeTimeouts{} and \ConcLoopTimeouts{} timeouts, respectively.
One further instance has an unresolved termination status in all settings
and receives the same PAR-1 penalty.
\begin{table}[tbp]
\centering
\caption{Concurrent results on the \ConcFullN{} retained instances with runs
for all three settings. PAR-1 times and solved counts use these instances;
waiting per synchronization uses the \ConcN{} instances solved by all settings. All entries are geometric means
except solved counts. Both ratios use the native clock as the baseline.}
\label{tab:concurrent-sync}
\footnotesize
\setlength{\tabcolsep}{5pt}
\begin{tabular}{@{}lrrrrr@{}}
\toprule
Setting & PAR-1 time (s) & Time ratio & Solved & Wait/sync (s) & Wait ratio \\
\midrule
Native clock & \ConcNativePAROneGM{} & $1.00\times$ & \ConcNativeSolved{} & \TerminalNativeWait{} & $\TerminalNativeWaitRatio{}\times$ \\
Loop clock ($10^9$) & \ConcLoopPAROneGM{} & $\ConcPAROneRatio{}\times$ & \ConcLoopSolved{} & \TerminalLoopWait{} & $\TerminalLoopWaitRatio{}\times$ \\
Loop clock ($2\times10^9$) & \textbf{\ConcDoublePAROneGM{}} & $\ConcDoublePAROneRatio{}\times$ & \ConcDoubleSolved{} & \TerminalDoubleWait{} & $\TerminalDoubleWaitRatio{}\times$ \\
\bottomrule
\end{tabular}
\end{table}

To examine search effort and synchronization frequency, we next consider
the \ConcN{} instances solved by all settings. On this common solved set,
relative to the uninstrumented native baseline, the
$10^9$-loop logical clock gives a geometric-mean speedup of \ConcNineSpeedup{},
corresponding to \SI{\ConcNineReduction}{\percent} less total solving time, and is faster on
\ConcNineWins{} of \ConcN{} instances (\SI{\ConcNineWinPct}{\percent}). These comparisons describe the common solved set rather than the full
SCIP-solvable set.

\begin{figure}[!htbp]
\centering
\newcommand{\ConcurrentScatterN}{223}
\newcommand{\ConcurrentScatterFasterN}{146}
\newcommand{\ConcurrentScatterLowerWaitN}{0}
\begin{tikzpicture}
\begin{groupplot}[
 group style={group size=1 by 1,horizontal sep=1.15cm},
 width=0.42\textwidth,height=0.42\textwidth,scale only axis,
 grid=major,grid style={gray!20},
 tick label style={font=\scriptsize},label style={font=\scriptsize},
 title style={font=\small},
 legend style={font=\scriptsize,draw=none,legend columns=3},
]
\nextgroupplot[xmode=log,ymode=log,title={Solve time},xmin=0.0758577575,xmax=12022.6443,ymin=0.0758577575,ymax=12022.6443,xlabel={Native default: time (s)},ylabel={Loop-based clock: time (s)}]
\addplot[black!65,solid,forget plot] coordinates {(0.0758577575,0.0758577575) (12022.6443,12022.6443)};
\addplot[green!65!black,dashed,thin,forget plot] coordinates {(0.0758577575,0.0612714125) (12022.6443,9710.86446)};
\addplot[only marks,mark size=0.85pt,opacity=0.65,mark=*,green!65!black] coordinates {
(237.985994832,123.215813402)
(6.182205172,6.050188188)
(56.852962242,49.766213741)
(78.931234427,50.782746247)
(583.43608924,445.200682149)
(37.939010136,33.405854954)
(17.425291173,13.723048753)
(15.951926853,7.966025609)
(44.490830328,34.793056228)
(132.937911605,113.265834489)
(173.625484687,145.399737891)
(769.109682686,542.060031917)
(46.076010163,44.485019406)
(141.902981704,83.251515471)
(355.374902534,251.562066716)
(1219.84016997,1094.22644379)
(291.029846861,175.77102939)
(78.874839491,20.093341305)
(100.858588064,51.135978147)
(733.206363993,484.690918399)
(761.121430504,375.742490041)
(8.677464513,8.467767527)
(129.666431605,58.266493831)
(27.467678846,21.61906941)
(94.573882326,48.986885584)
(261.039242663,111.905638133)
(252.773185116,104.384201424)
(0.31415376,0.205043764)
(636.650889454,556.291739534)
(2521.36299771,356.821924007)
(1869.70497659,1636.26547596)
(613.044547445,84.265450784)
(74.001683731,65.314759816)
(644.357216791,597.475858373)
(362.975868459,332.384278203)
(21.819051526,17.902844913)
(179.191695131,61.798100118)
(243.888758929,219.587065295)
(26.09734171,22.480591788)
(1292.3199879,1231.81559965)
(43.812251612,29.401338554)
(686.769500598,562.307004799)
(1137.15132416,833.39736459)
(196.215726619,88.206472018)
(639.42536269,167.827691938)
(112.753292129,32.604478621)
(20.232081737,17.072510145)
(3252.20850156,1211.00496836)
(3641.95715471,1643.55318009)
(575.445025477,506.041736664)
(47.662493471,37.417313425)
(128.933101244,121.881636816)
(441.320882071,427.934494265)
(120.758363557,48.552652127)
(76.860775445,69.70756024)
(326.783623501,152.873915272)
(40.045161455,27.350505314)
(14.622645792,13.880340143)
(65.987217817,24.840200675)
(66.685344733,53.862176183)
(47.659713893,37.747126243)
(24.506144258,23.207927122)
(1143.05070086,870.830426308)
(85.080893804,69.770091039)
(99.838263044,77.904754483)
(1127.42414473,920.459255035)
(86.969512937,58.127675859)
(462.884070541,54.784717972)
(81.276040892,53.376904171)
(34.412431385,23.660361087)
(690.854086894,309.886051433)
(701.472764944,636.42270688)
(1026.30947544,726.011666814)
(2782.00211701,713.340268774)
(404.735205412,343.238894959)
(823.709877566,610.871008208)
(128.132260862,126.32437453)
(52.797220122,51.874408935)
(43.559422999,42.285243438)
(137.46387772,104.373342744)
(2638.71582639,2391.03243642)
(150.344293651,45.235897459)
(365.707026548,356.719542055)
(3447.14048552,2389.27730934)
(2498.7804898,2304.51209227)
(140.745445284,108.497532795)
(31.599653329,27.625812839)
(1320.51042644,161.544753965)
(3625.71241894,59.550057865)
(38.474104038,36.083208046)
(99.034492561,65.7460448)
(76.141271574,18.867803346)
(574.729716546,465.279286681)
(9.197604868,7.045781872)
(193.671151133,165.985682636)
(47.595520564,36.831993161)
(1640.73148544,54.710942941)
(36.563453506,23.638191683)
(3584.08895139,897.480394131)
(1759.73160045,395.59645234)
(34.587251311,26.27696779)
(3215.66418941,2285.69625981)
(118.403089772,114.935758427)
(11.21782691,9.66724699)
(19.84655622,6.374482183)
(933.089147679,695.55276437)
(285.263335586,225.116463052)
(66.757491724,40.14509315)
(256.94159231,101.79517353)
(18.776671043,7.480955619)
(196.437155829,189.826451579)
(50.6806325,37.348126435)
(35.325165865,31.030825059)
(48.381056409,32.048041376)
(150.165593085,99.029680891)
(111.908189812,104.207089946)
(1128.4596122,813.662038914)
(169.423622717,77.02195258)
(294.053775797,195.035312581)
(845.82422237,542.440594239)
(226.874356772,135.304306208)
(56.958144027,42.493604124)
(2496.40433772,324.54302182)
(30.650340407,25.90993051)
(98.202741142,55.335688243)
(66.416924805,44.86612134)
(2908.51999724,2104.25073588)
(219.287139833,195.59067082)
(1907.85703335,1880.75082387)
(117.2990436,60.510394916)
(228.490719959,69.607837977)
(126.836620983,121.542471514)
(291.672261825,229.534969135)
(49.107659008,41.994159789)
(644.7434361,188.123224399)
(977.146854176,595.633200201)
(67.595098593,63.805794728)
(40.446997487,33.087069653)
(210.788146901,205.233215798)
(215.694793552,125.512237841)
(240.298730133,224.160968771)
(838.365564881,772.791975789)
(1557.31031794,1485.23033014)
(2536.52022456,1410.36917261)
(1120.35029762,1082.78697747)
(2728.24584427,2610.96326488)
};
\addplot[only marks,mark size=0.85pt,opacity=0.65,mark=*,red!90!black] coordinates {
(158.79939177,172.220369175)
(182.578388135,256.40277509)
(146.546186866,148.456600851)
(32.458842664,33.216617125)
(65.309898663,79.129752226)
(30.01030905,31.937028374)
(527.646497751,554.218932532)
(7.428272622,9.962094678)
(2065.95848816,2895.94742851)
(453.996569008,591.110023171)
(199.854873532,361.539672801)
(384.883011322,767.607675766)
(95.655478625,102.716235609)
(65.758687855,65.898580689)
(5.86129508,6.647179392)
(2141.67821319,2365.8831584)
(20.224982732,29.845608794)
(193.409282221,264.006337368)
(14.69020245,14.751796132)
(2184.59445378,3342.85686563)
(113.264759567,115.469609102)
(688.052650631,1920.48723531)
(216.628734971,844.802108147)
(392.626577719,597.164664909)
(41.837824381,42.070472089)
(178.461849517,360.290866282)
(5.552592028,10.789825112)
(786.722559009,834.267460935)
(463.494643925,520.417769641)
(9.830308314,21.391134578)
(23.295571915,56.31396815)
(17.484553618,20.827929234)
(4.050986803,6.801155524)
(1216.43077116,1250.09502458)
(31.285207206,31.822723245)
(486.949192709,562.23259311)
(264.12825252,281.56394701)
(69.896827612,73.626854559)
(2994.51846881,3393.3063069)
(1983.86044053,2341.38064344)
(1976.12604651,2442.18256276)
(445.444607924,1112.70204132)
(78.574592941,82.532547037)
(120.886146022,200.684819054)
(1895.62499496,3286.82203546)
(14.333655545,16.544339709)
(13.68928343,13.739047282)
(1.259593814,9.564390447)
(2422.14140176,2487.74159477)
(773.865389734,827.294975029)
(2450.55056027,2566.74865579)
(1162.50942624,1350.88626829)
(80.350208935,83.684143396)
(147.918005517,178.17217443)
(1328.66064823,2554.00364258)
(3.832976853,7.987589885)
(445.505594675,453.294518646)
(91.767503602,152.498780294)
(122.412377625,170.279771524)
(317.35334077,385.184935644)
(1254.98236941,1802.2287593)
(79.804633752,149.121133014)
(41.877560174,55.464458144)
(124.563198532,181.495847352)
(241.763415847,280.731010218)
(591.666289719,795.026856087)
(55.462243582,58.018927664)
(91.981868938,92.036229954)
(2.601591919,15.338552741)
(90.247934434,96.534260355)
(154.304782099,231.824627517)
(6.919630683,7.322704607)
(2524.46095672,3463.42248156)
(647.939950227,1122.74671974)
(86.883442146,90.662881821)
(1844.22209883,2263.42452283)
(931.842206213,1042.40808206)
};
\node[anchor=north west,font=\scriptsize,fill=white,fill opacity=0.85,text opacity=1,inner sep=2pt] at (rel axis cs:0.02,0.98) {GM ratio: 0.808};
\end{groupplot}
\end{tikzpicture}
\caption{Concurrent solve times on the \ConcurrentScatterN{} instances solved by all settings. Each point represents one instance. Both axes are logarithmic. Points below the solid equality line favor the loop-based clock. The dashed line shows the geometric-mean loop/native time ratio. The loop-based clock is faster on \ConcurrentScatterFasterN{} instances.}
\label{fig:concurrent-scatter}
\end{figure}
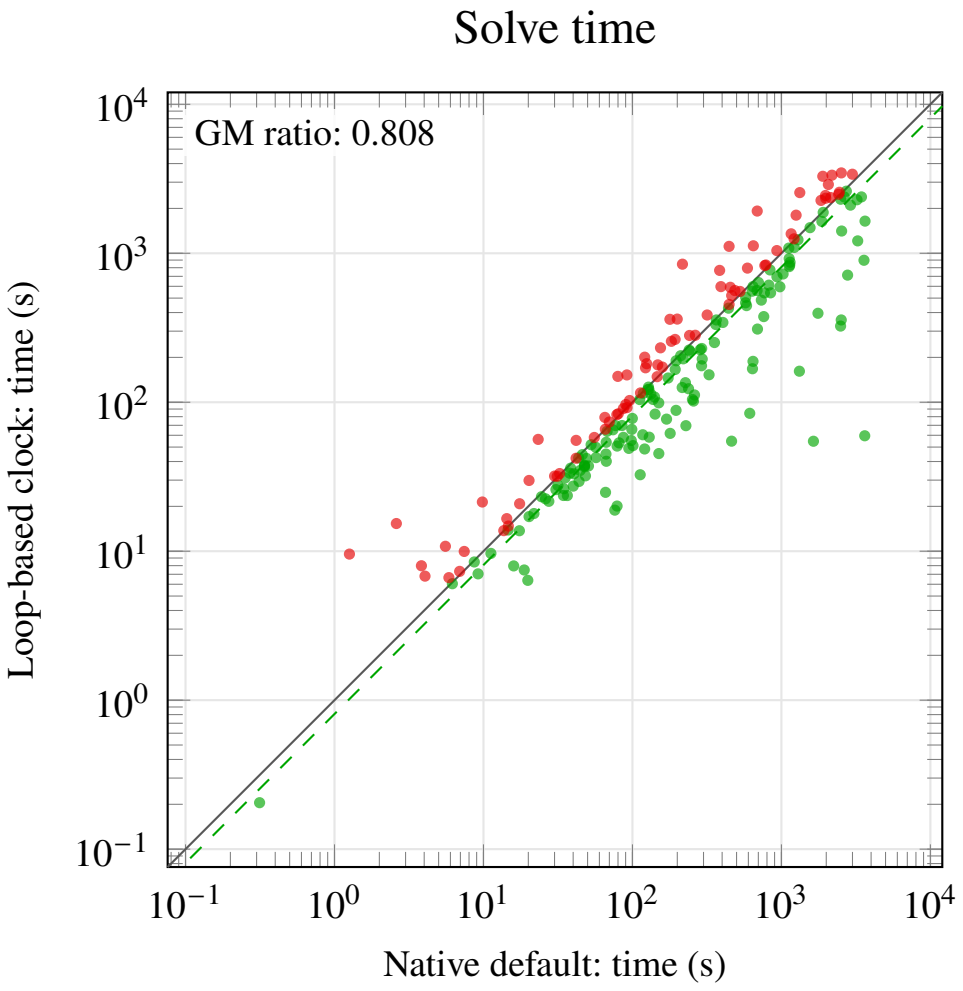

Figure~\ref{fig:concurrent-scatter} shows how solve times change across
instances in the common solved set. Points below the equality line favor the loop-based logical clock.
Relative to the native default, the loop-based logical clock uses \SI{\ConcNineNodeReduction}{\percent} fewer nodes in
the geometric mean and \SI{\ConcNineIterationReduction}{\percent} fewer LP iterations on
the \ConcNineIterationN{} instances with positive counts in all three timing runs.
These reductions are consistent with better-timed information exchange
reducing search effort.

On the same \ConcN{} common solved instances, geometric-mean synchronization
counts per worker are \ConcNativeSyncs{} for the native clock and
\ConcLoopSyncs{} for the $10^9$-loop clock. A doubled loop budget of
$2\times10^9$ loops gives \ConcAdjustedDoubleSyncs{} synchronizations per
worker, close to the native default. On the full comparison population,
the doubled budget gives a PAR-1 reduction of
\SI{\ConcDoublePAROneReduction}{\percent} (Table~\ref{tab:concurrent-sync}). The speedup
coincides with reduced search effort, although these observations do not
isolate the effect of coordination on search effort.

For each worker,
we record cumulative blocking time in synchronization barriers, including
the final barrier, and the time when it finishes its final synchronization call.
Let $b_{iw}$ denote this recorded barrier time, $e_{iw}$ the time when worker
$w$ finishes its final synchronization call, and $H_i=\max_w e_{iw}$ the time
when the last worker finishes its final synchronization call. Waiting per
synchronization is
\[
 W_i=\frac{\sum_{w=1}^{32}\bigl[b_{iw}+(H_i-e_{iw})\bigr]}{N_i},
\]
where $N_i$ is the total number of worker synchronization calls.
Barrier blocking and idle time after the final synchronization call are disjoint, so final
waiting is counted once. This measure excludes active synchronization work,
other unmeasured lock contention, and parent-process work after $H_i$.
On the \ConcN{} instances solved by all settings, geometric-mean waiting per
synchronization decreases by \SI{\TerminalLoopWaitReduction}{\percent} for the
$10^9$-loop clock and \SI{\TerminalDoubleWaitReduction}{\percent} for the doubled
budget (Table~\ref{tab:concurrent-sync}).

\section{Conclusion}

Automatic loop counting provides a common rule for measuring repeated work
across optimization solvers without selecting and calibrating separate
counters for each component. Our open-source tool \texttt{rucks} applies
this rule throughout a declared source boundary. In the evaluated linear
and mixed-integer programming solvers, loop counts track wall-clock running time
more closely than conventional iteration and node counts, both
across instances and between solvers, with modest collection overhead.
They also track wall-clock time
more closely than the native deterministic-time
measures in SCIP and CP-SAT. In the MIP experiments, their tracking accuracy
is comparable to Xpress's native work units, without selecting
solver-specific operations or tuning weights.
The same counting rule supports comparisons even between simplex and
interior-point methods, whose algorithmic iterations represent different
operations.

The concurrent SCIP case study demonstrates a further use of loop counts as
a logical clock for coordinating search. With the tested synchronization
budget, the loop-based clock reduces solve time relative to SCIP's native
clock and reduces measured waiting time per synchronization on instances
solved by all settings. These results suggest that
automatically collected loop counts can support both performance analysis
and solver coordination.
They therefore support reporting loop counts alongside running time in solver
benchmarks, with the instrumented source boundary made explicit. Differences
in loop-body costs limit the correspondence between counts and time, so both
measurements remain necessary.
Together, they give solver comparisons a
stronger empirical basis. An improvement can be assessed by how much measured
work it saves as well as how quickly that work executes.

Future work could use loop counts to set work limits for solver components,
such as the subproblems solved by large-neighborhood-search heuristics.
Node limits can represent substantially different amounts of work when a
change in search strategy shifts effort between enumeration and processing
individual nodes.
Loop-based limits could provide a more consistent work
budget across these strategies. Another direction is to assign static
weights to loops automatically from their body size. This would retain an automatic, hardware-independent
rule while accounting for some differences in loop-body costs.

\bibliographystyle{splncs04}
\bibliography{refs}

\end{document}